\documentclass[11pt,reqno]{amsart}
\usepackage[T1]{fontenc}
\usepackage{lmodern,amsmath,amssymb}
\usepackage[margin=1.1in]{geometry}
\usepackage{microtype}
\usepackage[colorlinks=true,linkcolor=blue,citecolor=blue,urlcolor=blue]{hyperref}

\newtheorem{theorem}{Theorem}[section]
\newtheorem{lemma}[theorem]{Lemma}
\newtheorem{proposition}[theorem]{Proposition}
\newtheorem{corollary}[theorem]{Corollary}
\newtheorem*{maintheorem}{Main theorem}
\newcommand{\norm}[1]{\left\lVert #1\right\rVert}
\newcommand{\clco}{\overline{\operatorname{co}}}
\DeclareMathOperator{\diam}{diam}
\DeclareMathOperator{\Lip}{Lip}

\title[The weak fixed point property in spaces isomorphic to \(c_0\)]%
{Every Banach space isomorphic to \(c_0\) has the weak fixed point property}
\author{C. S. Barroso}
\address{Departamento de Matem\'atica, Universidade Federal do Cear\'a,
60455-360 Fortaleza, CE, Brasil}
\email{cleonbar@mat.ufc.br}
\date{Version 5, December 5, 2026}
\subjclass[2020]{Primary 47H10; Secondary 46B03, 46B15}
\keywords{Nonexpansive mapping, weak fixed point property, approximate fixed point, equivalent norm, unconditional basis}

\begin{document}
\begin{abstract}
We prove that every real Banach space isomorphic to a subspace of \(c_0\)
has the weak fixed point property. Given a minimal weakly compact convex
set for a fixed-point-free nonexpansive map, we construct approximate fixed
points converging weakly to a point of the set. After centering, their finite
subsums are unbounded on every subsequence. To rule out a uniform bound
on the finite subsums of a subsequence, we compose averages of maps
built from resolvents, using groups of increasing sizes. The assumed
bound yields a single norm-one functional whose value on the total
sum of the selected groups exceeds that bound.
Weakly null sequences in \(c_0\) have subsequences with
uniformly bounded finite subsums, a property preserved by isomorphisms.
The argument also applies to subspaces of \(c_0\)-sums of Schur spaces.
A quantitative estimate for sums of equal-sized groups yields the weak
fixed point property for every equivalent norm on \(c_0\oplus_\infty\ell_3\).
For a space with a \(1\)-suppression unconditional basis we prove a
quotient criterion. If the kernel embeds isomorphically into \(c_0\)
and the quotient embeds with distortion less than two into a space with
a basis that is \(1\)-unconditional for changes of signs, the original space has the
weak fixed point property. An example with a Schreier quotient satisfies
this criterion and has optimal embedding distortion two for the whole space.
We also deduce from the Radon--Nikod\'ym fixed point theorem that every
real Banach space with an unconditional basis and without an isomorphic
copy of \(c_0\) has the weak fixed point property.
\end{abstract}
\maketitle

\section{Introduction}

All Banach spaces in this paper are real. Let \(C\) be a subset of a Banach space \(X\). A map \(T:C\to C\)
is \emph{nonexpansive} if \(\norm{Tx-Ty}\le\norm{x-y}\) for all
\(x,y\in C\). The space \(X\) has the \emph{weak fixed point property}
(w-FPP) if every nonexpansive self-map of every nonempty weakly
compact convex subset of \(X\) has a fixed point. 

The space \(c_0\) of scalar sequences tending to zero has the w-FPP
in its usual supremum norm \cite{Maurey,Lin}. Equivalent norms have
the same weakly compact sets, but can have different nonexpansive
maps. Khamsi and Sims asked whether \(c_0\) has the w-FPP in every
equivalent norm \cite[\S 4, question (4)]{KS}.

For compact metrizable \(K\) of finite Cantor--Bendixson height, the
w-FPP of \(C(K)\) follows from a result of Elton, Lin, Odell and
Szarek \cite[Corollary~3]{ELOS}. Dom\'inguez Benavides and Jap\'on
Pineda gave an equivalent formulation and observed that this class
contains spaces isomorphic to \(c_0\) at arbitrarily large
Banach--Mazur distance from \(c_0\) in its usual norm
\cite[Corollary~3.2 and the subsequent remark]{DJP}.
Poulios proved the w-FPP for a particular space at Banach--Mazur
distance exactly two from \(c_0\)
\cite[Proposition~2.1 and Theorem~3.1]{Poulios}.
We answer the question of Khamsi and Sims affirmatively and state
the result in its equivalent hereditary form.

\begin{maintheorem}
Every Banach space isomorphic to a subspace of \(c_0\) has the weak fixed
point property. In particular, \(c_0\) has the weak fixed point property
in every equivalent norm.
\end{maintheorem}

To see why the two formulations are equivalent, let \(J:X\to c_0\)
be an isomorphic embedding of arbitrary distortion. Transport the
norm of \(X\) to \(Y=J(X)\) and denote it by \(p\). Choose \(0<a\le b\)
with \(a\|y\|_\infty\le p(y)\le b\|y\|_\infty\) on \(Y\). Put
\[
 N(x)=\inf_{y\in Y}\bigl(p(y)+b\|x-y\|_\infty\bigr)
 \qquad(x\in c_0).
\]
This function is homogeneous, and testing with \(y_1+y_2\) gives the
triangle inequality. The bounds \(a\|x\|_\infty\le N(x)\le b\|x\|_\infty\)
follow from the triangle inequality in \(c_0\) and the choice \(y=0\).
For \(x\in Y\), the inequality \(p(x)\le p(y)+b\|x-y\|_\infty\)
and the choice \(y=x\) give \(N(x)=p(x)\). A weakly compact convex
subset of \(Y\) is weakly compact in \((c_0,N)\) under the inclusion,
and the distances on that subset agree. Thus the assertion for all
equivalent norms on \(c_0\) implies the assertion for \(X\).
The converse follows by taking \(Y=c_0\).

Alspach constructed a fixed-point-free isometry on a weakly compact
convex subset of \(L^1[0,1]\) obtained by intersecting an order interval
with a single affine hyperplane \cite{Alspach}. Dowling, Lennard and
Turett extended this construction to finitely many affine constraints,
giving conditions under which every closed bounded convex subset of
\(L^1[0,1]\) containing the resulting intersection admits a
fixed-point-free nonexpansive self-map \cite[Theorem~2]{DLT}.

These examples suggest a general question. If a nonempty weakly
compact convex subset of a Banach space admits a fixed-point-free
nonexpansive self-map, what does this imply about weakly null
sequences in the space?

To answer this question, we draw on the resolvent construction in
the OpenAI preprint on reflexive spaces \cite{OpenAI}. We find
approximate fixed points \(y_n\) converging weakly to a point \(a\)
of the set and consider the weakly null sequence \(u_n=y_n-a\).
Suppose that its finite subsums are uniformly bounded on some
subsequence. By composing averages of maps built from the resolvents,
we select enough successive groups on that subsequence for a single
norm-one functional to exceed the proposed bound on their total sum.
Thus the finite subsums of \(u_n\) are unbounded on every subsequence.
Given an isomorphic embedding \(J:X\to c_0\), a coordinate selection
in \(c_0\) gives a subsequence of the images \(Ju_n\) with uniformly
bounded finite subsums. Applying \(J^{-1}\) to these sums gives the
contradiction in \(X\).

Section~\ref{sec:small} compares stabilized sums of lengths \(r\)
and \(hr\) on the same subsequence. The applications in that section
include the w-FPP for every equivalent norm on \(c_0(\ell_1)\) and on
\(c_0\oplus_\infty\ell_3\). In Section~\ref{sec:bases} we apply the
Radon--Nikod\'ym extension presented in Tanaka's expository note
\cite[Theorem~1.1]{EM} to spaces with an unconditional basis and no
isomorphic copy of \(c_0\), obtaining the w-FPP for all such spaces.

Section~\ref{sec:quotient} gives a quotient criterion for spaces with
a \(1\)-suppression unconditional basis. Passing to the quotient by a
closed subspace isomorphic to a subspace of \(c_0\) preserves the
limiting norm of the stabilized averages of a weakly null sequence.
The hypothesis that the quotient embeds with distortion less than two
enters in the final comparison of two vectors. In the example of
Section~\ref{sec:example}, the Schreier quotient itself has a basis
that is \(1\)-unconditional for changes of signs. The least distortion
with which the whole space embeds into a space with such a basis is two.

\section{Preliminaries on minimal sets and resolvents}

Suppose a nonexpansive map on a nonempty weakly compact convex set
has no fixed point. Among its nonempty weakly compact convex invariant
subsets there is a minimal one, denoted by \(K\). Indeed, each decreasing
chain has nonempty intersection by compactness, and this intersection
is convex and invariant. Zorn's lemma applies. A singleton invariant
set would give a fixed point. Thus \(\diam K>0\), and scaling the norm by
\(1/\diam K\) allows us to assume \(\diam K=1\) throughout the construction.
Write \(d(z)=\norm{Tz-z}\) for the \emph{defect}. A sequence with defect
tending to zero is an \emph{approximate fixed point sequence}.

\begin{lemma}[Goebel--Karlovitz diameter lemma]\label{lem:gk}
If \(z_n\in K\) and \(d(z_n)\to0\), then \(\norm{z_n-a}\to1\)
for every \(a\in K\). In particular, for each \(a\in K\) and \(\delta>0\)
there exists \(\rho>0\) such that
\begin{equation}\label{eq:far}
 d(z)<\rho,\quad z\in K\quad\Longrightarrow\quad \norm{z-a}>1-\delta .
\end{equation}
\end{lemma}
\begin{proof}
We give the minimal-set argument behind the diameter lemma
\cite{Goebel,Karlovitz}. If a norm-continuous convex function \(p\) on
\(K\) satisfies \(p(Tx)\le p(x)\), every nonempty sublevel set is
closed, convex and invariant. It is weakly compact, since a norm-closed
convex set is weakly closed. Minimality forces every such sublevel set
to equal \(K\), so \(p\) is constant.

First apply this observation to \(s(x)=\sup_{y\in K}\norm{x-y}\).
Indeed \(K=\clco T(K)\), because this closed convex hull lies in \(K\)
and its image under \(T\) lies in \(T(K)\). Thus
\[
s(Tx)=\sup_{y\in K}\norm{Tx-Ty}\le s(x).
\]
The constant value of
\(s\) is \(\diam K=1\).

Next set \(p(x)=\limsup_n\norm{x-z_n}\). This is convex and
\(1\)-Lipschitz, and
\(\norm{Tx-z_n}\le\norm{x-z_n}+d(z_n)\), so \(p\) has a constant value
\(b\le1\). If \(z\) is a weak cluster point of the sequence, then
\(\norm{x-z}\le b\) for every \(x\in K\), by weak lower semicontinuity
of the norm. Hence \(1=s(z)\le b\). Applying the same reasoning to
every subsequence gives the claimed limit. Failure of \eqref{eq:far}
would produce \(z_n\in K\) with \(d(z_n)<1/n\) and
\(\norm{z_n-a}\le1-\delta\), contradicting the limit.
\end{proof}

For \(j\ge2\) and \(z\in K\), let \(R_jz\) solve
\[
 R_jz=j^{-1}z+(1-j^{-1})T(R_jz).
\]
The right-hand side, regarded as a function of the unknown, is a
contraction of the complete metric space \(K\) into itself. Thus
\(R_jz\) exists and is unique. Subtracting the equations at two inputs
gives \(\Lip(R_j)\le1\). The equations also give
\begin{equation}\label{eq:res}
 d(R_jz)\le 1/j,\qquad \norm{R_jz-z}\le(j-1)d(z).
\end{equation}
For the first estimate, \(T(R_jz)-R_jz=j^{-1}(T(R_jz)-z)\).
For the second, bound \(\norm{T(R_jz)-z}\) by
\(\norm{R_jz-z}+d(z)\) and use
\(R_jz-z=(1-j^{-1})(T(R_jz)-z)\).

For each \(m\ge2\), let \(\mathcal G_m\) consist of maps obtained from
the identity and the \(R_j\), \(j\ge m\), by finitely many compositions
and pointwise convex combinations. A pointwise convex combination sends
\(z\) to \(\sum_i\lambda_i F_i(z)\) with fixed nonnegative weights of
sum one. Convexity of \(K\) keeps its values in \(K\).
Every \(F\in\mathcal G_2\) is nonexpansive and has a finite constant
\(c_F\) such that
\begin{equation}\label{eq:move}
 \norm{Fz-z}\le c_Fd(z)\qquad(z\in K).
\end{equation}
This follows from \eqref{eq:res} by induction. For a convex
combination take the weighted average of the constants. For a
composition use
\(\norm{F(Gz)-z}\le\norm{Gz-z}+\norm{Fz-z}\).
Finally set
\[
 \mathcal J_m=\{R_j\circ G:j\ge m,\ G\in\mathcal G_m\}.
\]
These families decrease with \(m\). Every map in \(\mathcal J_m\) has
defect at most \(1/m\) at every output, by the first part of \eqref{eq:res}.

\section{A point of weak recurrence}\label{sec:anchor}

We need maps \(H_n\) whose values at a \emph{single} point \(a\)
converge weakly to \(a\). Merely placing \(a\) in the closed convex hull
of the orbit would give convergence of convex combinations. An extreme
point turns that information into recurrence of individual orbit values.

\begin{lemma}\label{lem:anchor}
There exist \(a\in K\) and \(H_n\in\mathcal J_{n+2}\) such that
\(y_n=H_n(a)\rightharpoonup a\). In particular \(d(y_n)\to0\), and
\(\norm{Fy_n-y_n}\to0\) for every fixed \(F\in\mathcal G_2\).
\end{lemma}

\begin{proof}
Put \(K_1=K\). Inductively choose \(K_m\subset K_{m-1}\) minimal
among nonempty weakly compact convex sets invariant under each
\(R_j,\ j\ge m\). The preceding set is admissible and chain
intersections give existence just as for \(K\). Then
\(L=\bigcap_{m\ge2}K_m\) is nonempty, weakly compact and convex.
Choose an extreme point \(a\) of \(L\) by the Krein--Milman theorem.
Thus \(a\) cannot be a nontrivial convex combination of two distinct
points of \(L\).

For each \(m\), the set \(C_m=\clco\{H(a):H\in\mathcal J_m\}\)
equals \(K_m\), where the closure is in norm. To see this, \(a\in K_m\)
and all the maps defining \(\mathcal G_m\) preserve \(K_m\), so
\(C_m\subset K_m\). Each finite convex combination of these orbit
values has the form \(Q(a)\) for a map \(Q\in\mathcal G_m\).
Its image under \(R_j,\ j\ge m\), is again an orbit value, since
\(R_j\circ Q\in\mathcal J_m\). Continuity in norm now gives
\(R_j(C_m)\subset C_m\), and minimality gives \(C_m=K_m\).
This argument works for nonlinear \(R_j\).

Let \(B_m\) be the weak closure of \(\{H(a):H\in\mathcal J_m\}\).
These compact sets are decreasing, and \(D=\bigcap_m B_m\) lies in
\(L\). For every continuous linear functional \(f\), \(C_m=K_m\)
implies \(\max_{B_m}f\ge f(a)\). The nested compact sets
\(B_m\cap\{f\ge f(a)\}\) thus have a common point. Consequently
\(\sup_D f\ge f(a)\) for every \(f\), so Hahn--Banach separation gives
\(a\in\clco D\).

We show directly why extremality implies \(a\in D\). If \(a\notin D\),
a basic weak neighborhood of \(a\) misses \(D\). Its complement covers
\(D\) by finitely many closed half-spaces \(f_i(z-a)\ge\eta_i>0\)
(allowing both signs of the functionals). Let \(C_i'\) be the closed
convex hull of the part of \(D\) in the \(i\)-th half-space, omitting
empty parts. Each \(C_i'\) is weakly compact in \(L\) and excludes \(a\).
The convex hull of their union is weakly compact: it is the image of
their product times the finite simplex under the weighted-sum map.
It contains \(\clco D\). Thus \(a\) is a convex combination of points
in the \(C_i'\), contrary to its extremality in \(L\).

It remains to obtain a sequence. The minimal set \(K\) is norm
separable. Indeed, start with one point and replace a set \(E\)
successively by \(\clco(E\cup T(E))\). Each step preserves
separability, and the norm closure of the increasing union is convex,
invariant by continuity, and contained in \(K\). Minimality makes it
all of \(K\). The closed linear span of \(K\) is therefore separable.
A countable family of norm-one functionals separates its points:
choose a norming functional at each member of a countable dense subset
of its unit sphere and extend by Hahn--Banach. The evaluation map
defined by these functionals embeds the weakly compact \(K\) continuously
and injectively into a countable product of intervals. A continuous
bijection from a compact space to a Hausdorff image is a homeomorphism,
so the weak topology of \(K\) is metrizable. From a decreasing weak
neighborhood base at \(a\), choose its \(n\)-th neighborhood and
\(H_n\in\mathcal J_{n+2}\) with \(H_n(a)\) in that neighborhood,
using \(a\in B_{n+2}\). The two remaining assertions follow from
\eqref{eq:res} and \eqref{eq:move}.
\end{proof}

\section{Finite sums and the proof of the main theorem}\label{sec:proof}

Keep \(a,H_i,y_i\) from Lemma~\ref{lem:anchor} and put \(u_i=y_i-a\).
The next lemma uses only finitely many prescribed lengths. This
formulation will also give an estimate for the growth of the sums.

\begin{lemma}\label{lem:groups}
Fix \(B>1\), an integer \(h>2B\), and integers
\(r_1=1,\ r_{j+1}\ge32B r_j\) for \(1\le j<h\). Write
\(N=r_1+\cdots+r_h\). On every infinite subsequence of \((u_i)\)
and in every tail of that subsequence, there exists a finite set \(I\)
of indices in the tail such that
\[
 |I|\in\{r_1,\ldots,r_h,N\},\qquad
 \norm{\sum_{i\in I}u_i}\ge B .
\]
\end{lemma}

\begin{proof}
Fix the subsequence and tail. Assume that all sums of the indicated
lengths in this tail have norm less than \(B\). We will select \(h\)
successive groups of indices there and find one norm-one functional
whose value on their total sum exceeds \(B\).

With \(\delta=1/(8r_h)\), apply \eqref{eq:far} at \(a\). Choose
\(m\) so large that \(1/m<\rho\) and set \(F_0=R_m\), \(w_0=F_0(a)\).
Thus
\begin{equation}\label{eq:outside}
 \norm{z-a}>1-\frac1{8r_h}\qquad (z\in F_0(K)).
\end{equation}
All the group sizes have already been chosen, so \(F_0\) remains fixed
throughout the induction.

Suppose \(F_{j-1}\in\mathcal G_2\) is fixed. Set \(w_{j-1}=F_{j-1}(a)\). By Lemma~\ref{lem:anchor}, we may choose a set \(I_j\) of \(r_j\) indices in the prescribed tail, beyond all previously chosen indices, such that
\[
 \norm{F_{j-1}(y_i)-y_i}<\frac1{8r_j}\qquad(i\in I_j).
\]
Define
\[
 G_j=\frac1{r_j}\sum_{i\in I_j}H_i,\qquad
 F_j=F_{j-1}\circ G_j,\qquad w_j=F_j(a).
\]
The family \(\mathcal G_2\) is closed under these operations. First,
nonexpansiveness and the bound on sums of length \(r_j\) give
\begin{equation}\label{eq:drift}
 \norm{w_j-w_{j-1}}\le\norm{G_j(a)-a}
 =\frac1{r_j}\norm{\sum_{i\in I_j}u_i}<\frac B{r_j}.
\end{equation}
Second, \(G_j(a)\) is the average of the points \(y_i\) with \(i\in I_j\).
For fixed \(i\in I_j\), one of the \(r_j\) terms in the difference
\(G_j(a)-y_i\) is zero. Each other term before division has norm at
most \(\diam K=1\). Hence
\begin{align}
 \norm{w_j-y_i}
 &\le \norm{F_{j-1}(G_j(a))-F_{j-1}(y_i)}
       +\norm{F_{j-1}(y_i)-y_i} \notag\\
 &< 1-\frac1{r_j}+\frac1{8r_j}.\label{eq:gain}
\end{align}
The gain \(1/r_j\) is small for an individual point, but the group
contains \(r_j\) points.

To retain this gain at the final stage, sum \eqref{eq:drift} over later
groups. Their total displacement is at most
\[
\| w_h - w_j\|\leq \sum_{\ell>j}\frac B{r_\ell}
 \le\frac{B}{r_j}\sum_{p=1}^\infty (32B)^{-p}=\frac{B}{(32B-1)r_j}<\frac1{8r_j}.
\]
Combining with \eqref{eq:gain} yields
\(\norm{w_h-y_i}\le 1-3/(4r_j)\) for \(i\in I_j\).
The order of composition gives \(w_h\in F_0(K)\), so
\eqref{eq:outside} applies to this \emph{same} point \(w_h\).
Choose \(f\in X^*\) of norm one with \(f(w_h-a)=\norm{w_h-a}\).
For each \(i\in I_j\),
\[
 f(u_i)\ge \norm{w_h-a}-\norm{w_h-y_i}>
 \frac{3}{4r_j}-\frac1{8r_h}\ge\frac1{2r_j}.
\]
Adding over the disjoint groups gives
\[
 \norm{\sum_{j=1}^h\sum_{i\in I_j}u_i}
 \ge\sum_{j=1}^h\sum_{i\in I_j} f(u_i)>h/2>B.
\]
The sum has length \(N\) and lies in the chosen tail, a contradiction.
\end{proof}

\begin{corollary}\label{cor:nobound}
No subsequence of \((u_i)\) has uniformly bounded sums over its finite
subsets of indices.
\end{corollary}
\begin{proof}
Given a bound \(C\), use Lemma~\ref{lem:groups} with \(B>\max\{1,C\}\).
\end{proof}

\begin{lemma}\label{lem:c0}
Every weakly null sequence \((v_i)\) in \(c_0\) has a subsequence
with uniformly bounded sums over its finite subsets.
\end{lemma}
\begin{proof}
Put \(M=\sup_i\norm{v_i}_\infty<\infty\). By a gliding hump argument,
choose a subsequence \((v_{i_j})\) and successive finite intervals \(I_j\)
such that \(b_j=P_{I_j}v_{i_j}\) satisfies
\(\|v_{i_j}-b_j\|_\infty\le 2^{-j}\): coordinatewise convergence
to zero makes the head through the preceding interval small, and
membership of \(v_{i_j}\) in \(c_0\) then makes its tail small.
The \(b_j\) have disjoint supports and norm at most \(M\), so for
every finite \(F\subset\mathbb N\),
\[
 \norm{\sum_{j\in F}v_{i_j}}_\infty
 \le \norm{\sum_{j\in F}b_j}_\infty+\sum_{j\in F}2^{-j}\le M+1 .
\]
\end{proof}

\begin{proof}[Proof of the main theorem]
If \(J:X\to c_0\) is an isomorphic embedding and \(X\) fails the w-FPP,
apply Lemma~\ref{lem:c0} to the weakly null sequence \((Ju_i)\), where
\((u_i)\) is given by Corollary~\ref{cor:nobound}.
Applying the bounded inverse \(J^{-1}:J(X)\to X\) to the selected finite
sums gives a subsequence of \((u_i)\) with uniformly bounded finite sums,
contradicting that corollary.
\end{proof}

\section{Spaces with small sums of weakly null vectors}\label{sec:small}

\subsection*{The size of stabilized sums}
The groups of increasing sizes in Section~\ref{sec:proof} give the
unbounded finite sums needed for the theorem on subspaces of \(c_0\).
For spaces in which such sums can already be unbounded, we ask how
fast their norms must grow with the number of terms. To compare sums
of lengths \(r\) and \(hr\), we use \(h\) groups of the same size \(r\)
on a single subsequence of the vectors in Lemma~\ref{lem:anchor}.
A subsequence is called stabilized here if each limit
\[
 A_u(r)=\lim_{n_1<\cdots<n_r,\ n_1\to\infty}
             \norm{\sum_{i=1}^r u_{n_i}}
\]
exists along the subsequence. This means that for any tolerance all
\(r\)-term sums in a sufficiently late tail are within that tolerance
of \(A_u(r)\). This is the case of coefficients all equal to one in
the spreading model construction of Brunel and Sucheston \cite{BS}.
Their selection gives simultaneous limits for every finite list of
scalar coefficients. For the sums used here, the selection works as
follows. For each pair of integers
\(r,k\ge1\), partition the bounded interval of possible norms into
finitely many intervals of length at most \(1/k\), and color the
\(r\)-element subsets by these intervals. The infinite Ramsey theorem \cite{Ramsey}
gives an infinite homogeneous subset. Refine successively for the
countably many pairs and take a diagonal subsequence. Every fixed
pair then controls a tail.

In Lemma~\ref{lem:groups}, the gain obtained for each index in the
\(j\)-th group had to survive the full displacement from \(w_j\) to
\(w_h\). If all groups had size \(r\) and their sums had norm at most
\(B\), the gain would be \(1/r\) before errors, while
\eqref{eq:drift} would bound the later displacement by \((h-j)B/r\).
Increasing \(r\) alone would leave their ratio unchanged. We now
follow the input received by the \(j\)-th averaging map. When comparing
its output with \(y_i\) for an index \(i\) in that group, only the
summand indexed by \(i\) needs the displacement estimate. Its weight
\(1/r\) gives the additional factor that makes equal group sizes useful.

\begin{theorem}[Sums of equal-sized groups]\label{thm:equal-groups}
On every stabilized subsequence of the recurrent vectors \(u_i=y_i-a\),
write \(A(r)=A_u(r)\). For all positive integers \(h,r\),
\begin{equation}\label{eq:equal-groups}
 A(hr)\ \ge\ \sum_{k=0}^{h-1}\left(1-\frac{kA(r)}{r}\right)_+,
 \qquad t_+=\max\{t,0\}.
\end{equation}
\end{theorem}
\begin{proof}
Fix \(h,r\) and \(0<\varepsilon<1\). By stabilization there is one tail
in which every \(r\)-term sum has norm at most \(A(r)+\varepsilon\)
and every \(hr\)-term sum has norm at most \(A(hr)+\varepsilon\).
Choose an outer resolvent \(F_0=R_m\) such that
\(\norm{z-a}>1-\varepsilon\) for all \(z\in F_0(K)\), using
\eqref{eq:far} and \eqref{eq:res}.

Choose \(h\) successive groups \(I_1,\ldots,I_h\) in this tail, each
of cardinality \(r\). At step \(j\), after \(F_{j-1}\) has been fixed,
take the indices of \(I_j\) so late that
\(\norm{F_{j-1}(y_i)-y_i}<\varepsilon\) for each \(i\in I_j\).
Lemma~\ref{lem:anchor} permits this choice. As before, set
\[
 G_j=r^{-1}\sum_{i\in I_j}H_i,\qquad F_j=F_{j-1}\circ G_j,\qquad
 w=F_h(a).
\]
For each \(j\), keep track of the actual input that \(G_j\) receives
in the expression for \(w\). It is
\(x_j=G_{j+1}\circ\cdots\circ G_h(a)\), with \(x_h=a\). Since
\(\norm{G_\ell(a)-a}\le(A(r)+\varepsilon)/r\), the triangle inequality
and nonexpansiveness give
\[
 \norm{x_j-a}\le
 \min\!\left\{1,\frac{(h-j)(A(r)+\varepsilon)}{r}\right\}.
\]
Indeed \(x_j=G_{j+1}(x_{j+1})\), so each step adds at most
\(\norm{G_{j+1}(a)-a}\), and \(x_j,a\in K\) give the bound one.

Fix \(i\in I_j\). In the average \(G_j(x_j)\), the term with index
\(i\) is at distance at most \(\norm{x_j-a}\) from \(y_i=H_i(a)\).
All other terms are at distance at most one. Using
\(w=F_{j-1}(G_j(x_j))\) and the choice of \(I_j\), we obtain
\[
 \norm{w-y_i}
 \le \norm{G_j(x_j)-y_i}+\varepsilon
 \le 1-\frac{1-\norm{x_j-a}}{r}+\varepsilon .
\]
Here the displacement of the later groups is divided by \(r\)
because it enters through a single term of the average.

Take \(f\in X^*\) of norm one with \(f(w-a)=\norm{w-a}\).
Since \(w\in F_0(K)\), subtraction gives
\[
 f(u_i)\ge \norm{w-a}-\norm{w-y_i}
 \ge \frac{1}{r}\left(1-\frac{(h-j)(A(r)+\varepsilon)}{r}\right)_+
       -2\varepsilon .
\]
The same functional detects all \(hr\) terms. Summing over the groups
and using the upper bound on \(hr\)-term sums in the selected tail gives
\[
 A(hr)+\varepsilon
 \ge\sum_{k=0}^{h-1}\left(1-\frac{k(A(r)+\varepsilon)}r\right)_+
       -2hr\varepsilon .
\]
Now let \(\varepsilon\downarrow0\) with \(h,r\) fixed.
\end{proof}

\begin{corollary}\label{cor:growth}
On each such subsequence, \(M(n)=\max_{1\le r\le n}A_u(r)\) satisfies
\[
 M(n)\ge \tfrac12\lfloor n^{1/3}\rfloor\qquad(n\ge1).
\]
Moreover, with \(\theta=(3-\sqrt5)/2\),
\[
 \limsup_{r\to\infty}\frac{A_u(r)}{r^\theta}\ge\frac12 .
\]
\end{corollary}
\begin{proof}
Put \(s=\lfloor n^{1/3}\rfloor\). If \(A(s^2)\ge s/2\), the first
claim follows. Otherwise apply \eqref{eq:equal-groups} with \(h=s\)
and \(r=s^2\). Each summand is at least \(1/2\), so \(A(s^3)\ge s/2\).
Both lengths tested are at most \(n\).

For the second claim, if \(A(r)\ge r^\theta\) for infinitely many
\(r\), the asserted limsup is at least one. Otherwise take \(r\) large
enough that \(A(r)<r^\theta\), and put \(h=\lfloor r^{1-\theta}\rfloor\).
Then \(A(r)/r\le1/h\), so \eqref{eq:equal-groups} gives
\(A(hr)\ge\sum_{k=0}^{h-1}(1-k/h)=(h+1)/2\).
Since \((1-\theta)^2=\theta\), we have
\(h/(hr)^\theta=h^{1-\theta}/r^\theta\to1\). The lengths \(hr\)
tend to infinity, proving the limsup bound.
\end{proof}

The exponent is sharp for inequality~\eqref{eq:equal-groups} alone.
Indeed \(A_0(r)=r^\theta\) satisfies it: writing \(s=r^{1-\theta}\),
the right-hand side is at most \(\min(h,s)\), since each term is at
most one and \((1-k/s)_+\le(1-1/s)^k\) for \(s>1\).
For \(s=1\) the sum is one. The bounds \(h\le s\) and \(h\ge s\)
give \(\min(h,s)\le(hr)^\theta\) in their respective ranges, with
equality at \(h=s\) by \(s^{1-\theta}=r^\theta\).

\subsection*{Criteria for small sums}
The two bounds in Corollary~\ref{cor:growth} give the following criteria.

\begin{proposition}\label{prop:small}
Let \(E\) be a Banach space in which every bounded weakly null sequence
has a stabilized subsequence \(v\) satisfying
\[
 \liminf_{n\to\infty}
 n^{-1/3}\max_{1\le r\le n} A_v(r)=0 .
\]
Every space isomorphic to a subspace of \(E\) has the w-FPP.
The same conclusion holds if each bounded weakly null sequence has a
stabilized subsequence satisfying \(A_v(r)=o(r^\theta)\), where
\(\theta=(3-\sqrt5)/2\).
\end{proposition}
\begin{proof}
Let \(J:X\to E\) be an isomorphic embedding. A minimal counterexample
in \(X\) yields the vectors \(u_i=y_i-a\) of Lemma~\ref{lem:anchor}.
Apply the hypothesis to \(Ju_i\), then stabilize the norms of the sums
in \(X\) on a further subsequence. The limits already obtained in \(E\)
survive this extraction. For each \(r\), \(A_u(r)\le
\norm{J^{-1}} A_{Ju}(r)\). Under the first hypothesis this contradicts
the lower bound for \(M(n)\) in Corollary~\ref{cor:growth}. Under the
second it gives \(A_u(r)/r^\theta\to0\), contrary to the limsup
estimate in the same corollary.
\end{proof}

For instance, suppose \(E\) has Farmaki's spreading-\((s)\) property
\cite{Farmaki}. This means that every normalized weakly null sequence
has a subsequence generating a spreading model equivalent to the unit
vector basis of \(c_0\). In such a model the norm of a sum of \(r\)
unit vectors is \(A_v(r)\), and equivalence to the \(c_0\) basis
bounds this number independently of \(r\). For a bounded weakly null
sequence first pass to a subsequence on which the norms tend to a
number \(b\). If \(b=0\), all its fixed-length limits are zero. If
\(b>0\), normalize the vectors and apply spreading-\((s)\). For each
fixed \(r\), replacing the original vectors by \(b\) times their
normalizations changes a sufficiently late \(r\)-term sum by a quantity
tending to zero. Thus Proposition~\ref{prop:small} applies in both cases.

Another sufficient condition concerns only successive blocks of a
Schauder basis of \(E\). A block is a vector supported on a finite interval
of coordinates. Let \(D_E(r)\) be the supremum of the norms of sums of
\(r\) successive, disjoint blocks of norm at most one, allowing zero
blocks. If \(D_E(r)=o(r^{(3-\sqrt5)/2})\), the conclusion of
Proposition~\ref{prop:small} holds. Indeed, from a bounded weakly null
sequence one can extract \(v_{i_j}\) and successive blocks \(b_j\) with
\(\norm{v_{i_j}-b_j}<2^{-j}\). At each step the projection onto the
previous coordinates tends to zero in norm by finite dimensionality.
After the next vector is chosen its own tail tends to zero by convergence
of its basis expansion. This proves the selection. With
\(M=\sup_j\norm{b_j}\), any stabilized further subsequence satisfies
\(A_v(r)\le M D_E(r)\), since the sum of the errors in a late tail tends
to zero. The bound also holds for the maximum over lengths at most \(r\),
since \(D_E\) is nondecreasing.

For a Banach space \(E\), write
\[
 c_0(E)=\{(x_j)_{j\ge1}:x_j\in E,\ \lim_{j\to\infty}\|x_j\|_E=0\},
 \qquad \|(x_j)\|_{c_0(E)}=\sup_{j\ge1}\|x_j\|_E .
\]

\begin{corollary}\label{cor:lp}
Let \((3+\sqrt5)/2<p<\infty\). Every space isomorphic to a subspace
of \(c_0(\ell_p)\) has the w-FPP. In particular,
\(c_0\oplus_\infty\ell_3\) has the w-FPP in every equivalent norm.
\end{corollary}
\begin{proof}
A vector of \(c_0(\ell_p)\) is a sequence of rows in \(\ell_p\)
whose norms tend to zero, with norm the supremum of the row norms.
Enumerate the pairs of row and column indices to obtain a Schauder
basis of single-coordinate vectors: finite matrices are dense and
all coordinate projections are contractive. If \(b_1,\ldots,b_r\)
are disjoint blocks of norm at most one, their supports are disjoint
within each row \(j\). Writing \(b_i(j)\) for that row, we have
\[
 \left\|\sum_{i=1}^r b_i(j)\right\|_p^p
   =\sum_{i=1}^r\norm{b_i(j)}_p^p\le r .
\]
Taking the supremum over rows gives \(D_E(r)\le r^{1/p}\).
The hypothesis on \(p\) gives \(1/p<(3-\sqrt5)/2\), so the preceding
block criterion applies. Finally \(c_0\oplus_\infty\ell_3\) embeds
isometrically in \(c_0(\ell_3)\): put the \(\ell_3\) vector in the
first row and place each scalar of the \(c_0\) vector in the first
coordinate of a different subsequent row. Under an equivalent norm
on the domain this is still an isomorphic embedding.
\end{proof}

\begin{corollary}\label{cor:schur}
Let \(E_j\) have the Schur property for each \(j\). Every space
isomorphic to a subspace of \(Z=(\bigoplus_{j\ge1}E_j)_{c_0}\)
has the w-FPP. In particular this holds for every equivalent norm on
\(c_0(\ell_1)\).
\end{corollary}
\begin{proof}
The elements of \(Z\) are the sequences \(x=(x(j))\) with \(x(j)\in E_j\)
and \(\norm{x(j)}\to0\), with norm \(\sup_j\norm{x(j)}\).
If \(v_i\rightharpoonup0\) in \(Z\), then \(v_i(j)\rightharpoonup0\)
in \(E_j\). The Schur property says exactly that this implies norm
convergence. Thus the first \(m\) coordinates tend to zero in norm for
every fixed \(m\). For each fixed vector its tail tends to zero by the
definition of \(Z\). As above, extract \(v_{i_j}\) within \(2^{-j}\)
of vectors \(b_j\) supported on disjoint successive intervals of
\emph{outer} coordinates. Every finite sum of the \(b_j\) has norm at
most \(\sup_j\norm{b_j}\) because at each coordinate only one block
contributes. Adding the errors increases this bound by at most one.
Proposition~\ref{prop:small} applies. The last assertion uses the
Schur property of \(\ell_1\).
\end{proof}

The space \(c_0(\ell_1)\) contains \(c_0\) by choosing a fixed unit
vector in each outer coordinate. A single coordinate gives a copy of
\(\ell_1\). This also shows that \(c_0(\ell_1)\) cannot embed into
\(c_0\). Indeed the dual of every subspace of \(c_0\) is separable,
being a quotient of \(\ell_1=c_0^*\) by Hahn--Banach, whereas
\(\ell_1^*=\ell_\infty\) is nonseparable.

\subsection*{An example with unbounded sums}
There are spaces for which the quantitative bound in
Corollary~\ref{cor:growth} is useful even though some weakly null
sequences have unbounded sums on every subsequence.
Define \(M(0)=0\) and, for \(0<t\le1\), put
\[
 M(t)=\exp(e^2-e^{2/t}).
\]
Extend \(M\) above one by its tangent line at one. This is an increasing
convex function with \(M(1)=1\): on \((0,1]\) its first derivative
is positive and its second derivative is
\(4M(t)e^{2/t}(e^{2/t}-1-t)/t^4>0\).
Let \(h_M\) be the completion of finitely supported sequences in the
Luxemburg norm
\[
 \norm{x}_M=\inf\{\rho>0:\ \textstyle\sum_j M(|x_j|/\rho)\le1\}.
\]
Convexity gives the triangle inequality by taking a convex combination
with weights \(\rho/(\rho+\sigma)\) and \(\sigma/(\rho+\sigma)\).
Truncations are contractive and converge by density. The canonical
vectors therefore form a basis, invariant under signs and permutations.

For \(s,t\in(0,1]\) one has \(M(st)\le M(s)M(t)\). Indeed, for
\(a=1/s,b=1/t\) the function \(a\mapsto e^{2ab}-e^{2a}\) is
nondecreasing on \([1,\infty)\). Its value there is at least
\(e^{2b}-e^2\), as required after taking logarithms. Set
\[
 \phi(r)=\frac1{M^{-1}(1/r)}=\tfrac12\log(e^2+\log r).
\]
For each block \(b\) of norm at most one, continuity gives
\(\sum_j M(|b_j|)\le1\), so in particular \(|b_j|\le1\).
Dividing by \(\phi(r)\) decreases its modular sum to at most
\(M(1/\phi(r))=1/r\), by the product inequality. For \(r\) disjoint
blocks the modular sums add. Thus \(D_{h_M}(r)\le\phi(r)\), with
equality on \(r\) unit vectors. Since
\(\phi(r)=o(r^{1/3})\), every space isomorphic to a
subspace of \(h_M\) has the w-FPP.

The unit vectors are weakly null. Otherwise a functional would have
absolute value at least \(\delta>0\) on infinitely many of them.
Summing \(r\) such terms with their signs adjusted gives
\(r\delta\le\norm{f}\phi(r)\), impossible for large \(r\).
Yet their \(r\)-term sums have norm \(\phi(r)\to\infty\) on every
subsequence. Lemma~\ref{lem:c0} thus rules out an embedding into \(c_0\).
The space itself contains \(c_0\). To see this, take disjoint intervals
of lengths \(m_k\), and let \(b_k\) be constant on the \(k\)-th interval
with value \(a_k=M^{-1}(1/m_k)\) and zero elsewhere. Then \(\norm{b_k}=1\).
Since \(M(t/2)/M(t)\to0\) as \(t\downarrow0\), choose \(m_k\) so
large that \(m_k M(a_k/2)\le2^{-k}\). For any finitely supported
scalars with \(\sup_k|t_k|\le1\), the modular of
\(\sum_k t_k b_k/2\) is at most \(\sum_k2^{-k}=1\). Projecting
onto an interval where \(|t_k|\) is largest gives the reverse lower
bound \(\norm{\sum_k t_k b_k}\ge\sup_k|t_k|\). The map \(e_k\mapsto b_k\)
therefore extends to an isomorphic embedding of \(c_0\) into \(h_M\).

\section{Unconditional bases and the Radon--Nikod\'ym property}\label{sec:bases}

\begin{theorem}\label{thm:unconditional}
Every Banach space with an unconditional basis and without isomorphic
copies of \(c_0\) has the weak fixed point property.
\end{theorem}

We use one external fixed point theorem in this section. The RNP
extension in \cite[Theorem~1.1]{EM} states that a nonexpansive selfmap
of a nonempty weakly compact convex subset of a real Banach space with
the Radon--Nikod\'ym property has a fixed point. We give the details
showing that the basis hypothesis places the space within its scope.

A Schauder basis \((e_j)\) gives a unique norm-convergent expansion
\(x=\sum_j e_j^*(x)e_j\) of each \(x\in X\).
It is \emph{unconditional} if every such series converges to the same
sum under every permutation of its terms. The partial
sum projections are \(P_nx=\sum_{j\le n} e_j^*(x)e_j\). A basis is
\emph{boundedly complete} if boundedness of the partial sums
\(\sum_{j\le n}a_je_j\) of a scalar coefficient sequence implies their
convergence in norm.

\begin{proof}[Proof of Theorem~\ref{thm:unconditional}]
\emph{Step 1. Bounded completeness.}
For an unconditional basis there is a constant \(U\) such that every
finite coordinate multiplier with coefficients of absolute value at most
one has norm at most \(U\). Indeed, unconditional convergence makes
the finite signed sums bounded at each \(x\), and the uniform
boundedness principle bounds their operator norms. A diagonal multiplier
with coefficients in \([-1,1]\) is an average of finite sign multipliers
on the same coordinates. In particular the projection onto any finite
interval has norm at most \(U\).

Suppose bounded completeness fails. There exist scalars \(a_j\) such
that \(s_n=\sum_{j\le n}a_je_j\) satisfies \(\sup_n\norm{s_n}=M<\infty\)
but is not Cauchy. Choose successive disjoint finite intervals \(I_k\)
with \(z_k=\sum_{j\in I_k}a_je_j\) and \(\norm{z_k}\ge\eta>0\).
For every finitely supported scalar sequence \(t=(t_k)\),
\[
 \frac{\eta}{U}\norm{t}_\infty
 \ \le\ \norm{\sum_k t_kz_k}\
 \le\ UM\norm{t}_\infty .
\]
For the upper bound apply a coordinate multiplier to \(s_n\) for \(n\)
beyond the last interval used. For the lower bound project the sum
onto an interval where \(|t_k|=\norm{t}_\infty\).
Since the finitely supported sequences are dense in \(c_0\), the map
\(t\mapsto\sum_k t_kz_k\) extends to an isomorphic embedding of \(c_0\)
into \(X\), contrary to hypothesis. The basis is boundedly complete.

\emph{Step 2. The Radon--Nikod\'ym property.}
Recall that \(X\) has the RNP if every countably additive \(X\)-valued
measure \(\nu\) of bounded variation, absolutely continuous with respect
to a finite positive measure \(\mu\), has a Bochner integrable density
with respect to \(\mu\). For a measurable set \(A\), its variation
\(\lambda(A)=|\nu|(A)\) is the supremum of \(\sum_i\norm{\nu(A_i)}\)
over finite measurable partitions of \(A\). It is a finite positive
measure and \(\norm{\nu(A)}\le\lambda(A)\).

Fix such a \(\nu\). Apply the scalar Radon--Nikod\'ym theorem to the
signed measures \(e_j^*\nu\) relative to \(\lambda\), and call their
densities \(g_j\). Put \(g^{(n)}=\sum_{j\le n}g_je_j\). This is a
finite-dimensional density for \(P_n\nu\). Let \(C=\sup_n\norm{P_n}\),
which is finite. We claim that, off a single null set,
\(\norm{g^{(n)}(\omega)}\le C\) for every \(n\).
For a norm-one functional \(\phi\) on the range of \(P_n\),
\(\left|\phi(P_n\nu(A))\right|\le C\lambda(A)\) for every \(A\).
Its scalar density \(\phi(g^{(n)})\) therefore has absolute value at
most \(C\) almost everywhere. A countable dense set of norm-one
functionals on this finite-dimensional range suffices to compute its
norm. Taking the union of the exceptional null sets over those
functionals and over \(n\) proves the claim.

Bounded completeness gives a norm limit \(g(\omega)\) of the vectors
\(g^{(n)}(\omega)\) outside this null set. Set \(g=0\) on the
exceptional set. An almost everywhere norm limit of strongly measurable
functions is strongly measurable, and \(\norm g\le C\) almost
everywhere. Thus \(g\) is Bochner integrable relative to \(\lambda\).
Dominated convergence gives, for every measurable \(A\),
\[
 \int_A g\,d\lambda
 =\lim_n\int_A g^{(n)}\,d\lambda
 =\lim_n P_n\nu(A)=\nu(A).
\]
Since \(\nu\ll\mu\), also \(\lambda\ll\mu\), as is seen by partitioning
a \(\mu\)-null set. Multiplication of \(g\) by the scalar density
\(d\lambda/d\mu\) gives the required density with respect to \(\mu\)
(with value zero where that scalar density vanishes).
This proves the RNP. The fixed point theorem of \cite[Theorem~1.1]{EM}
now gives the w-FPP in the given norm.
\end{proof}

\section{A quotient criterion at distortion less than two}\label{sec:quotient}

A basis is \emph{\(1\)-suppression unconditional} if its coordinate
projections \(P_A\) are contractive. It is \emph{\(1\)-unconditional
for changes of signs} if multiplying its coordinates by arbitrary
signs preserves the norm. The hypotheses below concern two different
spaces. The first property is required in \(X\); the second is
required in the space into which the quotient embeds.

\begin{theorem}\label{thm:quotient}
Let \(X\) be a real Banach space with a \(1\)-suppression unconditional
Schauder basis. Suppose that \(Y\) is a closed subspace of \(X\)
isomorphic to a subspace of \(c_0\). If \(X/Y\), with its quotient
norm, embeds linearly with distortion strictly less than \(2\) into a
space with a Schauder basis that is \(1\)-unconditional for changes
of signs, then \(X\) has the w-FPP in its given norm.
\end{theorem}

We prove three facts. The first computes the norms of asymptotic
averages in a minimal counterexample. The second shows which part of
this computation survives passage to the quotient. The third uses
two disjoint blocks in the target of the embedding.

\begin{lemma}[Lin's averaging identity]\label{lem:linmean}
In a space with a \(1\)-suppression unconditional basis, let \(K,T\)
be as in Lemma~\ref{lem:gk}, let \(y_i\rightharpoonup a\) in \(K\)
with \(d(y_i)\to0\), and put \(u_i=y_i-a\). After passage to a
subsequence, for every \(k\ge1\) and all nonnegative
\(\lambda_1,\ldots,\lambda_k\) of sum one,
\[
 \lim_{n_1<\cdots<n_k,\ n_1\to\infty}
 \norm{\sum_{j=1}^k\lambda_j u_{n_j}}=1 .
\]
In particular \(A_u(k)=k\) for all \(k\).
\end{lemma}
\begin{proof}
We give a finite-coordinate proof of the projection argument in
\cite[proof of Theorem~3]{Lin}. By the block selection in
Section~\ref{sec:small}, pass to a subsequence with successive finite
intervals \(I_i\) such that \(\norm{(I-P_{I_i})u_i}\to0\).
Here \(I\) denotes the identity operator. This is the only subsequence
selection needed in the proof. Fix \(k\), the weights and \(\delta>0\).
Choose \(m\) so large that every point of \(R_m(K)\) is at distance
greater than \(1-\delta\) from \(a\), by \eqref{eq:far} and
\eqref{eq:res}. Keep \(m\) fixed while the indices tend to infinity.

For a \(k\)-tuple of indices put
\[
 b=\sum_{j=1}^k\lambda_j y_{n_j},\qquad z=R_m(b),\qquad
 P_j=P_{I_{n_j}},\qquad P=\sum_{j=1}^k P_j .
\]
The projection \(P\) is contractive, and
\(\norm{P(R_m(a)-a)}\to0\) uniformly as \(n_1\to\infty\): its
coordinates lie in a tail of the basis expansion of the fixed vector
\(R_m(a)-a\). Hence
\[
 \norm{P(z-a)}\le \norm{z-R_m(a)}+o(1)
                    \le \norm{b-a}+o(1).
\]
The diameter bound gives \(\norm{b-y_{n_j}}\le1-\lambda_j\).
Since \(m\) is fixed, \eqref{eq:res} gives
\[
 \norm{R_m(y_{n_j})-y_{n_j}}\le(m-1)d(y_{n_j})\longrightarrow0 .
\]
Nonexpansiveness now gives \(\norm{z-y_{n_j}}\le1-\lambda_j+o(1)\).
Since \(I-P_j\) is contractive and \(\norm{(I-P_j)u_{n_j}}\to0\),
\[
 \norm{(I-P_j)(z-a)}\le1-\lambda_j+o(1).
\]
The identity \(kI=P+\sum_{j=1}^k(I-P_j)\) combines these estimates:
\[
 k(1-\delta)< k\norm{z-a}
 \le \norm{b-a}+\sum_{j=1}^k(1-\lambda_j)+o(1)
 = \norm{b-a}+k-1+o(1).
\]
All errors tend to zero for fixed \(m,k\) as \(n_1\to\infty\).
The lower limit of \(\norm{b-a}\) is therefore at least \(1-k\delta\).
Since \(\norm{b-a}\le1\), letting \(\delta\downarrow0\) gives the
claim. Taking \(\lambda_j=1/k\) gives the assertion about \(A_u(k)\).
\end{proof}

For a stabilized bounded sequence \(v\) define
\[
 \gamma(v)=\lim_{k\to\infty}\frac{A_v(k)}{k}
           =\inf_{k\ge1}\frac{A_v(k)}{k}.
\]
Indeed, splitting a late tuple into two parts gives
\(A_v(k+l)\le A_v(k)+A_v(l)\). For fixed \(l\), write \(k=pl+s\)
with \(0\le s<l\) and set \(A_v(0)=0\). Dividing
\(A_v(k)\le pA_v(l)+A_v(s)\) by \(k\) proves the formula.
One can stabilize a sequence and its image by a bounded operator on
the same subsequence by applying the selection of
Section~\ref{sec:small} twice.

\begin{proposition}\label{prop:quotientmean}
Let \(X\) be a real Banach space with a \(1\)-suppression unconditional
Schauder basis, let \(Y\) be a closed subspace of \(X\) isomorphic to
a subspace of \(c_0\), and let \(q:X\to X/Y\) be the quotient map.
For every bounded weakly null
sequence \(u\) along which both sets of limits are stabilized,
\(\gamma(u)=\gamma(qu)\).
\end{proposition}
\begin{proof}
The inequality \(\gamma(qu)\le\gamma(u)\) follows from
\(\norm{qx}=\inf_{y\in Y}\norm{x-y}\le\norm{x}\). For the reverse
inequality, fix an integer \(l\ge1\) and a real number \(t>A_{qu}(l)\).
Form successive sums \(b_j\) of \(l\) terms of \(u\) far enough out
that \(\norm{qb_j}<t\). Choose \(v_j\in Y\) with
\(\norm{b_j-v_j}<t\). The sequence \(b_j\) tends weakly to zero
because \(l\) is fixed, and \(v_j\) is bounded.

Let \(J:Y\to c_0\) be an isomorphic embedding. By taking convergent
subsequences in each scalar coordinate and then a diagonal subsequence,
we may assume that \(Jv_j\) converges coordinatewise. Its boundedness
implies that \(f(Jv_j)\) is Cauchy for each \(f\in\ell_1=c_0^*\):
truncate \(f\) first, then pass to the limit in the finite sum.
Hahn--Banach extends each functional on \(J(Y)\) to \(c_0\).
Thus \(v_j\) is weakly Cauchy in \(Y\). Keep the corresponding \(b_j\).

Choose indices \(p_i<s_i<p_{i+1}\) and successive finite intervals
\(I_i\) of the basis of \(X\) so that, with \(P_i=P_{I_i}\),
\[
 \norm{b_{s_i}-P_i b_{s_i}}+\norm{P_i v_{p_i}}\longrightarrow0 .
\]
To do this, choose \(p_i\) beyond the last index used. Take a coordinate
cut beyond the preceding interval so that the tail of \(v_{p_i}\) has
norm less than \(2^{-i}\). Next take \(s_i>p_i\) so that the head of
\(b_{s_i}\) up to this cut has norm less than \(2^{-i}\), using weak
nullity and finite dimensionality. End \(I_i\) far enough out to leave
a tail of \(b_{s_i}\) of norm less than \(2^{-i}\). Contractivity on
the tail of \(v_{p_i}\) gives the other required estimate.

Put \(w_i=v_{s_i}-v_{p_i}\). These differences are weakly null in \(Y\).
Apply Lemma~\ref{lem:c0} to \(Jw_i\) and transfer its bound back to \(Y\).
On the selected subsequence there is a constant \(C\) with
\[
 \norm{\sum_{i\in F}\epsilon_iw_i}\le C
\]
for every finite \(F\) and all signs. Indeed, a signed sum is the
difference of the sums over its positive and negative index sets.
For independent equally likely signs,
\[
 \sum_{i\in F}P_iw_i=
 \mathbb E\!\left[
  \left(\sum_{i\in F}\epsilon_iP_i\right)
  \left(\sum_{j\in F}\epsilon_j w_j\right)\right].
\]
This expectation is a finite average. Mixed terms vanish and the
diagonal terms remain. The signed sum of the projections is the
difference of two contractive coordinate projections onto unions of
intervals. Hence \(\norm{\sum_{i\in F}P_iw_i}\le2C\), independently
of \(|F|\).

Finally,
\[
 \norm{b_{s_i}-P_iw_i}
 \le \norm{b_{s_i}-P_i b_{s_i}}+\norm{P_i(b_{s_i}-v_{s_i})}
       +\norm{P_i v_{p_i}}\le t+o(1).
\]
For fixed \(k\), add this estimate over \(k\) late, distinct indices.
The sum of the \(b_{s_i}\) consists of \(lk\) distinct terms of \(u\).
Stabilization and the bound \(2C\) give \(A_u(lk)\le kt+2C\).
The constant can depend on \(l,t\), which have remained fixed.
Divide by \(lk\), let \(k\to\infty\), and then let \(t\downarrow
A_{qu}(l)\). Taking the infimum over \(l\) proves the reverse inequality.
\end{proof}

\begin{lemma}\label{lem:signs}
Let \(J:V\to E\) be a linear embedding with distortion
\(D=\norm{J}\norm{J^{-1}}\), where the inverse acts on \(J(V)\).
Suppose the basis of \(E\) is \(1\)-unconditional for changes of signs.
Every weakly null sequence \(v_i\) in \(V\) has a subsequence on which,
for either choice of the upper sign,
\[
 \norm{v_i\pm v_j}\le D\norm{v_i\mp v_j}+o(1)
 \qquad(i<j,\ i\to\infty).
\]
\end{lemma}
\begin{proof}
Approximate a subsequence of \(Jv_i\) by successive blocks \(b_i\)
with errors \(\eta_i\to0\) as in Section~\ref{sec:small}. A change of
signs on the support of \(b_j\) gives \(\norm{b_i+b_j}=\norm{b_i-b_j}\).
Thus the norms of \(J(v_i+v_j)\) and \(J(v_i-v_j)\) differ by at most
\(2(\eta_i+\eta_j)\). Applying the bounds for \(J\) and \(J^{-1}\)
gives both inequalities.
\end{proof}

\begin{proof}[Proof of Theorem~\ref{thm:quotient}]
Take the sequence of Lemma~\ref{lem:anchor} in a minimal counterexample
and write \(u_i=y_i-a\). By Lemma~\ref{lem:linmean} and a further
stabilization for \(qu_i\), \(A_u(k)=k\) for all \(k\).
Proposition~\ref{prop:quotientmean} gives \(\gamma(qu)=1\). Since this
is an infimum and \(\norm{qu_i}\le\norm{y_i-a}\le1\), we have
\(k\le A_{qu}(k)\le k\) for every \(k\). In particular the sums
of two late terms have norms tending to \(2\). We also have
\(\norm{qu_i-qu_j}\le\norm{y_i-y_j}\le1\). It is at this last step
that we use the embedding hypothesis on \(X/Y\). Applying
Lemma~\ref{lem:signs} to that embedding gives
\(2=A_{qu}(2)\le D<2\), a contradiction.
\end{proof}

\section{An oscillation norm and a Schreier quotient}\label{sec:example}

Write \(\mathcal S=\{F\subset\mathbb N:0<|F|\le\min F\}\), where \(F\)
is finite. The classical Schreier space \(S\) is the completion of
the finitely supported real sequences for the norm
\[
 \norm{x}_S=\sup_{F\in\mathcal S}\sum_{i\in F}|x_i|.
\]
Its canonical basis is \(1\)-unconditional for changes of signs.
On \(c_0\) put \(\norm{a}_{\mathrm{osc}}=\sup_{i,j}|a_i-a_j|\).

This first factor is isometric to the space studied by Poulios
\cite[Proposition~2.1 and Theorem~3.1]{Poulios}. His norm on
\(c_{00}\) is \(\|x\|_P=\sup_{p\le q}|\sum_{j=p}^q x_j|\).
For \(x\in c_{00}\), set \((Ux)_n=\sum_{j\ge n}x_j\). Then
\[
 \sum_{j=p}^q x_j=(Ux)_p-(Ux)_{q+1},\qquad
 \|x\|_P=\|Ux\|_{\mathrm{osc}}.
\]
The inverse on \(c_{00}\) is \(a\mapsto(a_n-a_{n+1})_{n\ge1}\),
so \(U\) extends to an onto isometry of the completions.
Poulios computed the distance to the usual \(c_0\) and proved the
w-FPP of this factor. The following proposition compares the embedding
distortions of the product and its quotient for the full class of
targets with a basis that is \(1\)-unconditional for changes of signs.

\begin{proposition}\label{prop:osc}
The space \(X=(c_0,\norm{\cdot}_{\mathrm{osc}})\oplus_\infty S\)
has the w-FPP. Its quotient by the first factor is \(c_0\)-saturated
and fails the RNP. The least distortion of an embedding of \(X\) itself
into a space with a basis \(1\)-unconditional for changes of signs is
exactly \(2\).
\end{proposition}
\begin{proof}
For \(a\in c_0\), zero belongs to the closure of its coordinate values.
Their diameter therefore lies between \(\norm{a}_\infty\) and
\(2\norm{a}_\infty\). Replacing any coordinates by zero can only
decrease this diameter. It follows that the canonical basis in the
first factor is \(1\)-suppression unconditional. In the maximum norm
the interleaved bases of the two factors form a Schauder basis, and a
coordinate projection acts contractively in each factor.

Take \(Y=(c_0,\norm{\cdot}_{\mathrm{osc}})\times\{0\}\). For \(x=(a,s)\)
we have
\[
 \norm{x+Y}=\inf_{b\in c_0}\max\{\norm{a-b}_{\mathrm{osc}},
 \norm{s}_S\}=\norm{s}_S .
\]
The infimum is attained at \(b=a\). The identity embedding
of the quotient into \(S\) therefore has distortion one.
Theorem~\ref{thm:quotient} gives the w-FPP. By Odell's Theorem~B
\cite{Odell}, \(S\) is \(c_0\)-saturated: every infinite-dimensional
closed subspace contains an isomorphic copy of \(c_0\). In particular
\(S\) fails the RNP, which passes to closed subspaces and is preserved
by isomorphisms. To recall why \(c_0\) fails it, in the usual unit ball
every slice has diameter two. For a slice defined by \(f\in\ell_1\),
choose a finitely supported point strictly inside the defining
half-space and in the unit ball. Changing an unused, sufficiently late
coordinate to \(1\) or \(-1\) keeps both points in the slice since
\(f_n\to0\). They are at distance two. This contradicts the
small-slice characterization of the RNP.

In \(X\) put \(v_i=(e_i,0)\). The sequence is weakly null since
equivalent norms on \(c_0\) give the same continuous functionals.
For distinct \(i,j\) the coordinate values of \(e_i+e_j\) are in
\(\{0,1\}\), and those of \(e_i-e_j\) include both \(1\) and \(-1\).
Thus \(\norm{v_i+v_j}=1\) and \(\norm{v_i-v_j}=2\).
For any proposed embedding of \(X\), the minus choice in
Lemma~\ref{lem:signs} gives \(2\le D\). Conversely the identity
\[
 X\longrightarrow(c_0,\norm{\cdot}_\infty)\oplus_\infty S
\]
has distortion at most two by the two bounds for the oscillation norm,
and the target has a sign-invariant interleaved basis. This proves
the asserted minimum. In this example passage to the quotient changes
the attainable embedding distortion from two to one.
\end{proof}

\subsection*{A test for the selection of convex blocks}
On the same underlying Schreier space consider a different norm,
\[
 \norm{x}_{\Sigma}=\sup_{F\in\mathcal S}\left|\sum_{i\in F}x_i\right|.
\]
Every nonempty subset of a member of \(\mathcal S\) belongs to
\(\mathcal S\), so deleting coordinates is contractive. Splitting \(F\)
according to the sign of \(x_i\) gives
\(\norm{x}_\Sigma\le\norm{x}_S\le2\norm{x}_\Sigma\).
Thus the space is still \(c_0\)-saturated. Its basis is weakly null
since the canonical basis is shrinking in the classical Schreier
space \cite[\S2]{Odell} and equivalent norms preserve weak convergence.

The set \(C=\clco\{0,e_1,e_2,\ldots\}\) is weakly compact by the
weak compactness theorem for closed convex hulls, applied to a weakly
convergent sequence together with its limit. Its diameter is one:
the generators are at mutual distance one, and taking convex hulls and
closures preserves the diameter. Each \(x\in C\) has \(0\le x_n\le1\)
and \(x_n\to0\), as follows by approximation by finite convex combinations
and \(\norm{\cdot}_\infty\le\norm{\cdot}_\Sigma\). Therefore
\[
 1-x_n\le\norm{e_n-x}_\Sigma\le1,\qquad
 \lim_n\norm{e_n-x}_\Sigma=1\quad(x\in C).
\]
If \(r\le n_1<\cdots<n_r\), the set of these indices itself belongs
to \(\mathcal S\). Consequently every convex combination of the
corresponding \(e_{n_j}\) has norm one, and their sum has norm \(r\).
Thus the metric conclusion of Lemma~\ref{lem:gk} and the identity of
Lemma~\ref{lem:linmean} can coexist with \(A(r)=r\) even in a
\(c_0\)-saturated space.

\smallskip
\noindent\emph{Fixed points on the Schreier simplex.}
This particular \(C\) has the fixed point property under every
equivalent norm on \(S\). Indeed, for each \(m\), the inequalities
\(x_n\ge0\) and \(\sum_{n=1}^m x_n\le1\) pass from finite convex
combinations of the generators to their limits by continuity of
the coordinate functionals. Thus \(\sum_n x_n\le1\) for \(x\in C\),
and every difference in \(C-C\) has absolutely summable coordinates.
Equivalent norms preserve \(C\), its weak compactness and the
unconditionality of the basis. To normalize the basis in a new norm
\(|\cdot|\), replace \(e_n\) by \(e_n/|e_n|\). This multiplies the
coordinates by the bounded factors \(|e_n|\), so absolute summability
persists. The domain criterion of Appendix~\ref{app:domain} now applies.

For comparison, the proof of Lemma~\ref{lem:groups} gives the following
precise condition on the dynamics. In its notation, let
\(z_j=\sum_{i\in I_j}\lambda_i^{(j)}y_i\) be successive convex blocks
of the recurrent points, with nonnegative weights summing to one in
each block. In a minimal counterexample one cannot have simultaneously
\begin{equation}\tag{*}\label{eq:star}
 d(z_j)\longrightarrow0,\qquad
 \sup_{F\subset\mathbb N\ {\rm finite}}
 \norm{\sum_{j\in F}(z_j-a)}<\infty .
\end{equation}
Indeed \(Q_j=\sum_{i\in I_j}\lambda_i^{(j)}H_i\) belongs to
\(\mathcal G_2\), \(Q_j(a)=z_j\), and \(z_j\rightharpoonup a\).
The first condition gives \(\norm{Fz_j-z_j}\to0\) for each fixed
\(F\in\mathcal G_2\) by \eqref{eq:move}. In the proof of
Lemma~\ref{lem:groups} replace the maps \(H_i\) by \(Q_j\) and their
values by \(z_j\). The outer resolvent still gives \eqref{eq:outside},
and the estimates \eqref{eq:drift} and \eqref{eq:gain} use just the
two properties above and the diameter bound. Choosing \(B\) greater
than the bound in \eqref{eq:star} gives a contradiction.
Mazur's lemma alone can give \(\norm{z_j-a}<2^{-j}\), but those
blocks satisfy \(d(z_j)\to d(a)>0\) by continuity. Obtaining both
conditions in a putative counterexample with a general unconditional
basis is a separate selection problem.

\appendix
\section{A fixed point criterion for a single domain}\label{app:domain}

We prove the domain criterion used for the Schreier simplex. We retain the notation of
Lemma~\ref{lem:anchor}, including the normalization \(\diam K=1\).

\begin{lemma}\label{lem:divergence}
Let \(f_i\in B_{X^*}\) satisfy \(f_i(y_i-a)\to1\). For every infinite
set of indices \(M\subset\mathbb N\) there is \(w\in K\) such that
\begin{equation}\label{eq:divergence}
 \sum_{i\in M}[f_i(w-a)]_+=\infty .
\end{equation}
\end{lemma}
\begin{proof}
Start with \(F_0=I\), \(w_0=a\). Suppose \(F_{j-1}\) and the preceding
finite sets \(I_1,\ldots,I_{j-1}\) are fixed. Put
\[
 \eta_j=\frac{2^{-j-3}}{\max(\{1\}\cup\{|I_\ell|:1\le\ell<j\})}.
\]
Since \(F_{j-1}\in\mathcal G_2\), the quantities
\(1-f_i(y_i-a)+\norm{F_{j-1}(y_i)-y_i}\) are nonnegative and tend
to zero. Beyond the preceding sets choose an infinite subset of \(M\)
on which their sum is less than \(1/8\), by choosing successive errors
smaller than \(2^{-k}/8\) for \(k\ge1\).
Since \(y_i-a\rightharpoonup0\), Mazur's lemma gives a finite
set \(I_j\) in this subset and convex weights \(\lambda_i\) such that
\(\norm{\sum_{i\in I_j}\lambda_i(y_i-a)}<\eta_j\).
Set \(G_j=\sum_{i\in I_j}\lambda_i H_i\),
\(F_j=F_{j-1}\circ G_j\), and \(w_j=F_j(a)\).
Then \(\norm{w_j-w_{j-1}}<\eta_j\).
For \(i\in I_j\), the term with weight \(\lambda_i\) in \(G_j(a)\)
equals \(y_i\). The other terms are at distance at most one from \(y_i\).
Therefore
\[
 \norm{w_j-y_i}\le1-\lambda_i+\norm{F_{j-1}(y_i)-y_i}.
\]
Using \(f_i(w_j-a)\ge f_i(y_i-a)-\norm{w_j-y_i}\) and summing the
chosen errors yields \(\sum_{i\in I_j} f_i(w_j-a)>7/8\).

The series of displacements is summable, so \(w_j\) has a norm limit
\(w\in K\). For each fixed \(j\), every later tolerance was chosen
after \(|I_j|\) was known. Thus
\(\sum_{\ell>j}\eta_\ell<1/(8|I_j|)\). Passing from \(w_j\) to \(w\)
costs less than \(1/8\) in the sum over \(I_j\).
Each of the infinitely many disjoint groups contributes more than
\(3/4\) to the sum of positive parts at this same \(w\), proving
\eqref{eq:divergence}.
\end{proof}

\begin{theorem}\label{thm:domain}
Let \(X\) have a normalized unconditional Schauder basis \((e_n)\)
with coordinate functionals \(e_n^*\). Let \(C\subset X\) be nonempty,
weakly compact and convex. If
\[
 \sum_{n\ge1}|e_n^*(x-y)|<\infty\qquad(x,y\in C),
\]
then every nonexpansive mapping from \(C\) to itself has a fixed point.
\end{theorem}
\begin{proof}
Suppose there is a minimal counterexample \(K\subset C\) for a map
\(T\). By dilating the sets and conjugating \(T\) by the same dilation,
we can assume \(\diam K=1\). This preserves the coordinate hypothesis.
Take \(a,y_i\) from Lemma~\ref{lem:anchor}.

\emph{Choice of functionals.}
Let \((k_j)_{j\ge1}\) be norm dense in \(K\) and put
\(c=\sum_{j\ge1}2^{-j}k_j\in K\). Choose \(f_i\in B_{X^*}\) with
\(f_i(y_i-c)=\norm{y_i-c}\to1\), by Lemma~\ref{lem:gk}.
The space \(X\) is separable since it has a Schauder basis. On a
subsequence \(f_i\) therefore converges weak-star to some \(f\in B_{X^*}\),
by weak-star compactness and metrizability of the dual ball.
For \(x\in K\),
\[
 f_i(x-c)\ge f_i(y_i-c)-\norm{y_i-x}\ge f_i(y_i-c)-1 .
\]
Taking limits gives \(f(x-c)\ge0\). Yet
\(\sum_{j\ge1}2^{-j}f(k_j-c)=0\), so all these nonnegative terms
vanish. By density \(f\) is zero on \(K-K\).
In particular \(f_i(c-a)\to0\), hence \(f_i(y_i-a)\to1\).
Write \(g_i=f_i-f\). Then \(g_i\) is weak-star null, has norm at most
two, and agrees with \(f_i\) on \(K-K\).

\emph{Uniform control of coordinate tails.}
Fix \(g\in X^*\) and put \(L_gx=(g(e_n)e_n^*(x))_{n\ge1}\).
This is a bounded operator from \(X\) to \(\ell_1\). Indeed, in any
finite sum of the absolute values choose signs so that all scalar
terms are positive. The signed coordinate projection of \(x\) has
norm at most \(U\norm{x}\), where \(U\) is a uniform bound on finite
signed coordinate projections. Applying \(g\) bounds the original
sum by \(U\norm{g}\norm{x}\). The difference set \(K-K\) is weakly
compact as a continuous image of \(K\times K\) in the weak topology.
Thus \(L_g(K-K)\) is weakly compact in \(\ell_1\), hence norm compact
by weak sequential compactness and the Schur property. Compact
subsets of \(\ell_1\) have uniformly small tails: truncate each
member of a finite norm net, then use the largest cutoff. We obtain
\[
 \lim_{N\to\infty}\sup_{x\in K-K}
    \sum_{n>N}|g(e_n)e_n^*(x)|=0 .
\]

\emph{Selection of disjoint intervals.}
Starting with \(N_0=0\), choose \(i_j>i_{j-1}\) (with \(i_0=0\))
so that the sum of \(|g_{i_j}(e_n)e_n^*(x)|\) over \(n\le N_{j-1}\)
is less than \(2^{-j-1}\) uniformly for \(x\in K-K\). This is possible
because there are only finitely many coordinates, each \(e_n^*\) is
bounded on \(K-K\), and \(g_i(e_n)\to0\). Next choose \(N_j>N_{j-1}\)
so that the sum beyond \(N_j\) is less than \(2^{-j-1}\) uniformly
there, now using the tail estimate for the fixed \(g_{i_j}\).
Writing \(I_j=(N_{j-1},N_j]\), we have
\(\sup_{x\in K-K}|g_{i_j}(x)-g_{i_j}(P_{I_j}x)|<2^{-j}\).
The intervals are disjoint and \(|g_{i_j}(e_n)|\le2\) by normalization.
Hence, for each \(x\in K-K\),
\[
 \sum_j|f_{i_j}(x)|=\sum_j|g_{i_j}(x)|
 \le 1+2\sum_n|e_n^*(x)|<\infty .
\]
Lemma~\ref{lem:divergence} on these same indices gives \(w\in K\)
for which even the positive parts diverge at \(x=w-a\in K-K\).
This contradiction proves the theorem.
\end{proof}

\section*{Acknowledgments}
This work was completed during the author's visit to the Department of
Mathematics at Texas A\&M University from December~1 to December~15, 2026.
The author thanks Professor Florent Baudier for the invitation and for
the opportunity to present the main result of this work at the Banach and Metric Space
Geometry Seminar.

\section*{Declaration of AI use}
The author used OpenAI tools to explore the ideas underlying the proof
that every reflexive Banach space has the fixed point property, as well
as the extension to spaces with the Radon--Nikod\'ym property presented
in Ryotaro Tanaka's expository note \cite{EM}. Some of the ideas the author put forward when
using these tools were inspired by his earlier work \cite{Barroso}.
The author also used these tools to prepare drafts of the manuscript,
review the arguments, and compare the proofs given here with those in
\cite{OpenAI} and \cite{EM}. \emph{The author takes responsibility for
the mathematical content and the final text.}

\section*{Open question}
The main theorem covers every renorming of \(c_0\).
Theorem~\ref{thm:unconditional} covers spaces with an unconditional
basis that contain no copy of \(c_0\). When such a copy is present,
Corollary~\ref{cor:schur} and Theorem~\ref{thm:quotient} settle further
cases. Neither an upper estimate on the sums of recurrent points nor
the required geometric control of a quotient has been established here
for an arbitrary unconditional basis. Khamsi and Sims discussed the general question in
\cite[\S~5]{KS}, and Barroso later formulated it explicitly as
question~(Q1) in \cite{Barroso}.

\medskip
\noindent\emph{Does every Banach space with an unconditional basis have the weak fixed point property?}


\begin{thebibliography}{99}
\bibitem{Alspach}
D. E. Alspach, A fixed point free nonexpansive map,
\emph{Proc. Amer. Math. Soc.} \textbf{82} (1981), 423--424.
\bibitem{Barroso}
C. S. Barroso, Remarks on the FPP in Banach spaces with unconditional
Schauder basis, \href{https://arxiv.org/abs/2302.11287}{arXiv:2302.11287v2}, 2023.
\bibitem{BS}
A. Brunel and L. Sucheston, On \(B\)-convex Banach spaces,
\emph{Math. Systems Theory} \textbf{7} (1974),
\href{https://doi.org/10.1007/BF01795947}{294--299}.
\bibitem{DJP}
T. Dom\'inguez Benavides and M. A. Jap\'on Pineda,
Fixed points of nonexpansive mappings in spaces of continuous functions,
\emph{Proc. Amer. Math. Soc.} \textbf{133} (2005),
\href{https://doi.org/10.1090/S0002-9939-05-08149-9}{3037--3046}.
\bibitem{DLT}
P. N. Dowling, C. J. Lennard and B. Turett, New fixed point free
nonexpansive maps on weakly compact, convex subsets of \(L^1[0,1]\),
\emph{Studia Math.} \textbf{180} (2007), 271--284.
\bibitem{ELOS}
J. Elton, P.-K. Lin, E. Odell and S. Szarek, Remarks on the fixed point
problem for nonexpansive maps, \emph{Contemp. Math.} \textbf{18} (1983),
\href{https://doi.org/10.1090/conm/018/728595}{87--120}.
\bibitem{EM}
\emph{Reading OpenAI's fixed-point argument in reflexive Banach spaces:
Ordered trees, finite switching, and an RNP extension},
Exact Mathematics with AI, expository note, version 1, October 16, 2026.
Publication responsibility: Ryotaro Tanaka.
\href{https://exactmathematics.org/topics/fixed-points-reflexive-banach-spaces/index.html}{Publication and manuscript}.
\bibitem{Farmaki}
V. Farmaki, On spreading \(c_0\)-sequences in Banach spaces,
\emph{Studia Math.} \textbf{135} (1999),
\href{https://doi.org/10.4064/sm-135-1-83-102}{83--102}.
\bibitem{Goebel}
K. Goebel, On the structure of minimal invariant sets for nonexpansive
mappings, \emph{Ann. Univ. Mariae Curie-Sk\l odowska Sect. A}
\textbf{29} (1975), 73--77.
\bibitem{Karlovitz}
L. A. Karlovitz, Existence of fixed points of nonexpansive mappings in a
space without normal structure, \emph{Pacific J. Math.} \textbf{66}
(1976), 153--159.
\bibitem{KS}
M. A. Khamsi and B. Sims,
\href{https://carmamaths.org/brailey/Research_papers/Ultra-methods\%20in\%20Metric\%20Fixed\%20Point\%20Theory.pdf}{Ultra-methods in metric fixed point theory},
in \emph{Handbook of Metric Fixed Point Theory}, Kluwer Academic
Publishers, 2001, 177--199.
\bibitem{Lin}
P.-K. Lin, Unconditional bases and fixed points of nonexpansive mappings,
\emph{Pacific J. Math.} \textbf{116} (1985), 69--76.
\bibitem{Maurey}
B. Maurey, Points fixes des contractions de certains faiblement compacts
de \(L^1\), \emph{S\'eminaire d'analyse fonctionnelle},
\'Ecole Polytechnique, 1980--1981,
\href{https://www.numdam.org/item/SAF_1980-1981____A8_0/}{expos\'e VIII}.
\bibitem{Odell}
E. Odell, On quotients of Banach spaces having shrinking unconditional
bases, \href{https://arxiv.org/abs/math/9201219}{arXiv:math/9201219},
Theorem~B and Section~2.
\bibitem{OpenAI}
OpenAI, \emph{Fixed Points of Nonexpansive Maps in Reflexive Banach Spaces},
September 24, 2026.
\href{https://github.com/openai/math/tree/main/preprints/Fixed-Points-of-Nonexpansive-Maps-in-Reflexive-Banach-Spaces-September-24-2026}{Preprint}.
\bibitem{Poulios}
C. Poulios, The fixed point property in a Banach space isomorphic to \(c_0\),
\emph{Comment. Math. Univ. Carolin.} \textbf{55} (2014), 195--202.
\bibitem{Ramsey}
F. P. Ramsey, On a problem of formal logic,
\emph{Proc. London Math. Soc.} (2) \textbf{30} (1930),
\href{https://doi.org/10.1112/plms/s2-30.1.264}{264--286}.
\end{thebibliography}
\end{document}